\documentclass[12pt]{article}

\usepackage{amsmath, epsfig, cite}
\usepackage{amssymb}
\usepackage{amsfonts}
\usepackage{latexsym}
\usepackage{float}
\usepackage{color}
\usepackage{booktabs}
\usepackage{graphicx}
\usepackage{caption}
\usepackage{mathtools}
\usepackage[colorlinks=true,linkcolor=blue,citecolor=blue,urlcolor=blue]{hyperref}

\newtheorem{thm}{Theorem}[section]

\newtheorem{conj}[thm]{Conjecture}
\newtheorem{lem}[thm]{Lemma}

\newcommand{\pf}{\noindent{\it Proof} }

\numberwithin{equation}{section}

\newcommand{\qed}{{\hfill$\square$}\medskip}

\begin{document}
	
	\begin{center}
		{\large\bf  Proofs of Two Conjectural $q$-Generalizations of Van Hamme's Supercongruence (J.2)  }
	\end{center}
	\vskip 2mm \centerline{Wei-Wei Qi}
	
	\begin{center}
		{\footnotesize MOE-LCSM, School of Mathematics and Statistics, Hunan Normal University,\\ Hunan 410081, P.R. China\\[5pt]
			{\tt wwqi2022@foxmail.com} \\[10pt]
		}
	\end{center}
	
	\vskip 0.7cm \noindent{\bf Abstract.} 
In this paper, by employing a basic hypergeometric series identity due to Rahman and a decomposition method at primitive roots of unity, we establish two parametric $q$-supercongruences conjectured by Guo and Xiao, both of which are related to Van Hamme's supercongruence (J.2). For the proof of the first conjecture, we impose an additional restriction on the parameter, so our result is a weaker version of the original claim.

	\vskip 2mm
	\noindent{\it MR Subject Classifications}: 33D15, 11A07, 11B65	
	
	\section{Introduction} 
	
In 1914, Ramanujan recorded the following identity \cite[p. 352]{in-1}:
\begin{equation}
	\sum_{k=0}^{\infty} \frac{(6k+1)\left(\frac12\right)_k^3}{k!^3 4^k}
	=\frac{4}{\pi}.
	\label{in-1}
\end{equation}
Here, $(x)_n=x(x+1)\cdots(x+n-1)$ denotes the rising factorial. In 1987, J. M. Borwein and P. B. Borwein \cite[pp. 177--187]{in-2} gave the first proof of the infinite series identity \eqref{in-1}. In 1997, Van Hamme \cite{in-3} proposed 13 conjectural supercongruences related to Ramanujan's formulas for $1/\pi$, which are now known as Ramanujan-type supercongruences. One particularly elegant $p$-adic analogue of \eqref{in-1} states that, for any prime $p>3$,
\begin{equation}
	\sum_{k=0}^{(p-1)/2}
	\frac{(6k+1)\left(\frac12\right)_k^3}{k!^3 4^k}
	\equiv (-1)^{(p-1)/2}p \pmod{p^4}.
	\label{in-2}
\end{equation}
This conjecture, listed as (J.2) by Van Hamme, was confirmed by Long \cite{in-4} using hypergeometric identities and $p$-adic analysis.  Since then, numerous related Ramanujan-type supercongruences have been established by various authors, stimulating further research on special functions and their arithmetic properties.

We now introduce the notation and conventions used throughout this paper. We use the standard notation for basic $q$-series. For a complex number $x$, a nonzero complex number $q$ with $|q|<1$, and an integer $m\geq 0$, the $q$-shifted factorial is defined by
\[
(x;q)_m=\prod_{k=0}^{m-1}(1-xq^k),
\qquad
(x;q)_0=1.
\]
For a positive integer $m$, we have
\[
(x;q)_{-m}=\frac{1}{(xq^{-m};q)_m}.
\]
The $q$-integer is defined by
\[
[n]=[n]_q:=\frac{1-q^n}{1-q}
=1+q+q^2+\cdots+q^{n-1}.
\]
Moreover, the $n$-th cyclotomic polynomial $\Phi_n(q)$ is given by
\[
\Phi_n(q):=
\prod_{\substack{1\leq d\leq n\\ \gcd(d,n)=1}}
(q-\xi^d),
\]
where $\xi$ is a primitive $n$-th root of unity.

Congruences between rational functions are understood in the usual reduced-denominator sense. More precisely, let $F(q)=A(q)/B(q)$, where $A(q),B(q)\in\mathbb Q[q]$ are relatively prime. If $B(q)$ is relatively prime to the modulus $C(q)$, then
\[
F(q)\equiv 0\pmod{C(q)}
\]
means that $C(q)$ divides $A(q)$ in $\mathbb Q[q]$.

In 2018, Guo proposed the following $q$-analogue of \eqref{in-2}: for any positive odd integer $n$, modulo $[n] \Phi_n(q)^3$,
\begin{equation}
	\sum_{k=0}^{(n-1)/2}
	[6k+1] \frac{(q;q^2)_k^2 (q^2;q^4)_k}{(q^4;q^4)_k^3} q^{k^2}
	\equiv
	(-q)^{(1-n)/2} [n]
	\left\{
	1 + \frac{(n^2-1)(1-q)^2}{24} [n]^2
	\right\}.  \label{in-3}
\end{equation}
It is readily seen that letting $q\to 1$ in \eqref{in-3} recovers the classical supercongruence \eqref{in-2}.

In 2020, Guo \cite{in-9} established the congruence \eqref{in-3} in full by employing the creative microscoping method introduced by Guo and Zudilin \cite{in-7}, together with the Chinese remainder theorem for coprime polynomials. The study of $q$-analogues of classical supercongruences has attracted considerable attention. For various related $q$-supercongruences and their extensions, we refer the reader to \cite{in-5,in-6,in-7,in-8,in-10,in-11} and the references therein.

Recently, Guo and Xiao \cite{03} further investigated the $q$-analogue of Van Hamme's conjecture (J.2) and obtained the following parametric generalization of the $q$-supercongruence \eqref{in-3}:
\begin{thm} \cite[Theorem 1.1]{03}    
	Let $n>1$ be an odd integer and $0\le s\le (n-1)/6$. Then
	\begin{align}
	\sum_{k=2s}^{(n-1)/2+2s}&[6k+1]
	\frac{(q;q^2)_{k-2s}(q;q^2)_{k+4s}(q^2;q^4)_{k+s}}{(q^4;q^4)_{k-2s}(q^4;q^4)_{k+s}^2(q^2;q^4)_{3s}}q^{(k-2s)^2} \notag\\
	&\equiv
	(-q)^{(1-n)/2}[n]
	\left\{1+\frac{(n^2-1)(1-q)^2}{24}[n]^2\right\}  \pmod{\Phi_n(q)^4}.   \label{Guo-Xiao-1}
	\end{align}	
\end{thm}

\begin{thm} \cite[Theorem 1.3]{03}    
	Let $n>1$ be an odd integer and $0\le s\le (n-1)/4$. Then, modulo $\Phi_n(q)^3$,
	\begin{equation}
	\sum_{k=s}^{(n-1)/2}
	[6k+1]
	\frac{(q;q^2)_{k-2s}(q;q^2)_{k+2s}(q^2;q^4)_k}
	{(q^4;q^4)_{k-s}(q^4;q^4)_{k+s}(q^4;q^4)_k}
	q^{k^2}
	\equiv
	(-1)^{(n-1)/2+s} q^{(1-n)/2+2s^2}[n].   \label{Guo-Xiao-2}
	\end{equation}	
\end{thm}
	
At the end of their paper, they posed the following two open problems.
\begin{conj} \cite[Conjecture 4.1]{03} \label{G-X-1}
	The $q$-supercongruence \eqref{Guo-Xiao-1} holds modulo $[n]\Phi_n(q)^3$.
\end{conj}
\begin{conj} \cite[Conjecture 4.2]{03}    \label{G-X-2}
	The $q$-supercongruence \eqref{Guo-Xiao-2} holds modulo $[n]\Phi_n(q)^2$.
\end{conj}

It is worth mentioning that the case $s=0$ of Conjecture 4.1 was previously established by Guo in \cite{in-9}. The authors of \cite{03} remarked that a natural approach to proving the above conjectures is to employ the roots-of-unity method used in \cite{in-7}. However, this method does not seem to be directly applicable in the present setting due to the presence of the additional parameter $s$. More recently, Liu and Tao \cite{02} confirmed a $q$-supercongruence conjectured by Guo \cite[Conjecture 4.1]{in-13} by combining period decomposition at primitive roots of unity with reflection cancellation within residue blocks. Motivated by these developments, we establish the following two results.
\begin{thm}   \label{Q-1}
Let $n>1$ be an odd integer, and let $p_{\min}(n)$ denote the smallest prime divisor of $n$. If $0\le s\le (n-1)/6$ and $6s<p_{\min}(n)$, then Conjecture \ref{G-X-1} holds.
\end{thm}

\textbf{Remark.} 
As our result requires the additional constraint \(6s<p_{\min}(n)\) on the parameter \(s\), our theorem establishes the original conjecture only under this extra condition.
\begin{thm}   \label{Q-2}
	Conjecture \ref{G-X-2} is true.
\end{thm}

The rest of the paper is organized as follows. In Section 2, by exploiting cancellation at primitive roots of unity of orders $d\mid n$, we establish two preliminary results. In Section 3, we prove Theorems \ref{Q-1} and \ref{Q-2}.

\section{Two Preliminary Theorems} 

\begin{thm} \label{thm:main-2}
	Let $n>1$ be an odd integer and let $s$ be a nonnegative integer satisfying $0\le s\le (n-1)/6$. Then
	\begin{equation}
		\sum_{k=2s}^{(n-1)/2+2s}[6k+1]\frac{(q;q^2)_{k-2s}(q;q^2)_{k+4s}(q^2;q^4)_{k+s}}
		{(q^4;q^4)_{k-2s}(q^4;q^4)_{k+s}^2}q^{(k-2s)^2}\equiv 0 \pmod{[n]}.
		\label{2h-1}
	\end{equation}
\end{thm}

\begin{thm}\label{thm:main-1}
	Let $n>1$ be an odd integer and let $s$ be a nonnegative integer satisfying
	$0\le s\le (n-1)/4$. Then
	\[
	\sum_{k=s}^{(n-1)/2}
	[6k+1]
	\frac{(q;q^2)_{k-2s}(q;q^2)_{k+2s}(q^2;q^4)_k}
	{(q^4;q^4)_{k-s}(q^4;q^4)_{k+s}(q^4;q^4)_k}
	q^{k^2}
	\equiv 0\pmod{[n]}.
	\]
\end{thm}

In order to prove Theorems \ref{thm:main-2} and  \ref{thm:main-1}, we need the following Lemmas.\\

Recall the following summation formula due to Rahman \cite[Eq. (4.6)]{04}:
\begin{align}
	&\sum_{k=0}^{\infty}
	\frac{(a;Q)_k(1-aQ^{3k})
		(\delta;Q)_k(Q/\delta;Q)_k(b;Q^2)_k}
	{(Q^2;Q^2)_k(1-a)
		(aQ^2/\delta;Q^2)_k
		(a\delta Q;Q^2)_k(aQ/b;Q)_k}
	\frac{a^kQ^{\binom{k+1}{2}}}{b^k}
	\notag\\
	&\qquad =
	\frac{(aQ,aQ^2,a\delta Q/b,
		aQ^2/(b\delta);Q^2)_\infty}
	{(aQ/b,aQ^2/b,aQ^2/\delta,
		a\delta Q;Q^2)_\infty}.
	\label{2h-3}
\end{align}
\begin{lem} \label{lem:aux-3}
	For every nonnegative integer $N$, we have
	\begin{equation}
		\sum_{k=0}^{N}[6k-2N]\frac{(q;q^2)_k(q^{-2N};q^2)_k(q^{1-2N};q^4)_k}
		{(q^4;q^4)_k(q^{3-2N};q^4)_k^2}q^{k^2}=0.\label{2h-4}
	\end{equation}
\end{lem}
\pf.
Apply Rahman's identity \eqref{2h-3} with
\[
Q=q^2,\qquad  a=q^{-2N},\qquad \delta=q,\qquad b=q^{1-2N}.
\]
The series terminates at $k=N$. After cancelling the common factor $(q;q^2)_k$ and multiplying both sides by $(1-q^{-2N})/(1-q)$, we obtain
\begin{align}
	\sum_{k=0}^{N}&[6k-2N]\frac{(q;q^2)_k(q^{-2N};q^2)_k(q^{1-2N};q^4)_k}
	{(q^4;q^4)_k(q^{3-2N};q^4)_k^2}q^{k^2}\notag\\
	&=\frac{1-q^{-2N}}{1-q}\frac{(q^{2-2N},q^{4-2N},q^2,q^2;q^4)_\infty}
	{(q,q^3,q^{3-2N},q^{3-2N};q^4)_\infty}. \label{2h-5}
\end{align}
For $N=0$, the identity is immediate. If $N=2m+1$ is odd, then
\[
(q^{2-2N};q^4)_\infty
=(q^{-4m};q^4)_\infty=0.
\]
If $N=2m$ is even and positive, then
\[
(q^{4-2N};q^4)_\infty
=(q^{-4(m-1)};q^4)_\infty=0.
\]
Thus the right-hand side of \eqref{2h-5} vanishes,
which proves \eqref{2h-4}.  \qed 	\\

For nonnegative integer $j$ and  $s$, define
\[
T_q(j;s)=[6j+12s+1]\frac{(q;q^2)_j(q;q^2)_{j+6s}(q^2;q^4)_{j+3s}}
{(q^4;q^4)_j(q^4;q^4)_{j+3s}^2}q^{j^2}.
\]
\begin{lem} \label{lem:aux-4}
	Let $d=2h+1>1$ be odd, let $\zeta$ be a primitive $d$-th root of unity, suppose that $0\le y\le \left\lfloor\frac h2\right\rfloor$, and $y=3s$. Put $	N=h-2y$. Then for $0\le u\le N$ satisfying $d\nmid 6u+4y+1$ and every nonnegative integer $t$, we have
	\begin{equation}
		\lim_{q\to\zeta}\frac{T_q((t+1)d+u;s)}{T_q(td+u;s)}
		=\frac{(2t+1)^3}{32(t+1)^3}\label{2h-8}
	\end{equation}
\end{lem}

\pf. Suppose that \(\gcd(c,d)=1\), and let \(r_0\) be the unique integer with \(0\le r_0<d\) such that
\[
A+cr_0\equiv0\pmod d.
\]
Then exactly one factor in the product \((q^A;q^c)_d\) vanishes at \(q=\zeta\). Writing \(E=A+cr_0\), we have \(\zeta^E=1\), and hence
\[
\lim_{q\to\zeta}\frac{1-q^E}{q-\zeta}
=-\frac{E}{\zeta}.
\]
Moreover, since \(\gcd(c,d)=1\), the residues \(A+cr\pmod d\), for \(0\le r<d\) and \(r\ne r_0\), run through \(1,2,\ldots,d-1\). Consequently,
\[
\prod_{\substack{0\le r<d\\r\ne r_0}}
(1-\zeta^{A+cr})
=\prod_{m=1}^{d-1}(1-\zeta^m)=d.
\]
Therefore,

\begin{equation}
	\lim_{q\to\zeta}
	\frac{(q^A;q^c)_d}{q-\zeta}
	=-\frac{dE}{\zeta}.
	\label{2h-10}
\end{equation}

From the definition of $T_q(j;s)$, we obtain
\begin{align}
	\frac{T_q(j+d;s)}{T_q(j;s)}&=\frac{[6j+6d+12s+1]}{[6j+12s+1]}q^{2jd+d^2}
	\notag\\
	&\quad\times
	\frac{(q^{2j+1};q^2)_d(q^{2j+12s+1};q^2)_d(q^{4j+12s+2};q^4)_d}
	{(q^{4j+4};q^4)_d(q^{4j+12s+4};q^4)_d^2}. \label{2h-9}
\end{align}

Now put $j=td+u$ and use $12s=4y$. The zero indices and the corresponding values of $E$ in the five $q$-shifted factorials in \eqref{2h-9} are as follows:
\[
\begin{array}{c|c|c}
	\text{Factor}&r_0&E\\ \hline
	(q^{2j+1};q^2)_d
	&h-u&(2t+1)d\\
	(q^{2j+12s+1};q^2)_d
	&h-u-2y&(2t+1)d\\
	(q^{4j+12s+2};q^4)_d
	&h-u-y&(4t+2)d\\
	(q^{4j+4};q^4)_d
	&d-u-1&4(t+1)d\\
	(q^{4j+12s+4};q^4)_d
	&d-u-y-1&4(t+1)d
\end{array}
\]
All these indices belong to $\{0,1,\ldots,d-1\}$ because $0\le u\le h-2y$.

Applying \eqref{2h-10} to these five factors, we obtain
\[
\frac{(2t+1)d\cdot(2t+1)d\cdot(4t+2)d}{4(t+1)d\cdot(4(t+1)d)^2}
=\frac{(2t+1)^3}{32(t+1)^3}.
\]
Moreover, since $d\nmid6u+4y+1$, the quotient of the two $q$-integers in \eqref{2h-9} tends to $1$ as $q\to\zeta$. Also,
\[
\lim_{q\to\zeta}q^{2jd+d^2}=1.
\]
Consequently, \eqref{2h-8} follows.  \qed

\begin{lem}\label{lem:aux-5}
	Let $d=2h+1>1$ be odd, and let $\zeta$ be a primitive $d$-th root of unity. Suppose that $0\le y\le\lfloor h/2\rfloor$ and $y=3s$. Let $N=h-2y$. Then
	\[
	\sum_{u=0}^{N}
	\lim_{q\to\zeta}T_q(u;s)=0.
	\]
\end{lem}

\pf. Put
	\[
	D=2N+1=d-4y.
	\]
	By the definition of \(T_q(u;s)\), we have
	\[
	T_q(u;s)=K_s(q)\tau_s(u;q),
	\]
	where
	\[
	K_s(q)=\frac{(q;q^2)_{6s}(q^2;q^4)_{3s}}{(q^4;q^4)_{3s}^2},
	\]
	and
	\[
	\begin{aligned}
		\tau_s(u;q)=[6u+12s+1]\frac{(q;q^2)_u(q^{12s+1};q^2)_u(q^{12s+2};q^4)_u}
		{(q^4;q^4)_u(q^{12s+4};q^4)_u^2}q^{u^2}.
	\end{aligned}
	\]
	Since \(12s=4y=d-D\), we obtain
	\[
	\tau_s(u;\zeta)=\tau_D(u;\zeta),
	\]
	where
	\[
	\begin{aligned}
		\tau_D(u;q)={}&[6u+1-D]\frac{(q;q^2)_u(q^{1-D};q^2)_u(q^{2-D};q^4)_u}
		{(q^4;q^4)_u(q^{4-D};q^4)_u^2}q^{u^2}.
	\end{aligned}
	\]
	
Moreover, since $4y\le 2h<d$, all exponents
occurring in the $q$-shifted factorials defining
$K_s(q)$ are positive and less than $d$.
Consequently, $K_s(\zeta)\ne0$.		
	
	For \(0\le u\le N\), the denominators
	\((q^4;q^4)_u\) and \((q^{4-D};q^4)_u\)
	do not vanish at \(q=\zeta\). Indeed, their exponents
	are respectively
	\[
	4r,\qquad 1\le r\le u\le N,
	\]
	and
	\[
	3-2N+4i,\qquad 0\le i\le u-1.
	\]
	The former are not divisible by \(d\), since
	\(\gcd(4,d)=1\) and \(r<d\). The latter are nonzero
	and lie strictly between \(-d\) and \(d\), so they
	are not divisible by \(d\) either.
	
	Consequently, we may specialize Lemma~\ref{lem:aux-3}
	at \(q=\zeta\). Since
	\[
	1-D=-2N,\quad
	2-D=1-2N,\quad
	4-D=3-2N,
	\]
	we obtain
	\[
	\sum_{u=0}^{N}\tau_D(u;\zeta)=0.
	\]
	Therefore,
	\[
		\sum_{u=0}^{N}\lim_{q\to\zeta}T_q(u;s)=K_s(\zeta)\sum_{u=0}^{N}\tau_s(u;\zeta)
		=K_s(\zeta)\sum_{u=0}^{N}\tau_D(u;\zeta)=0.
	\]
	
	This completes the proof.  \qed

\begin{lem}\label{lem:aux-2}
	Let $n>1$ be an odd integer and let $s$ be a nonnegative integer satisfying
	$0\le s\le (n-1)/4$. Then
	\[
	\sum_{k=s}^{(n-1)/2}[6k+1]
	\frac{(q;q^2)_{k-2s}(q;q^2)_{k+2s}(q^2;q^4)_k}
	{(q^4;q^4)_{k-s}(q^4;q^4)_{k+s}(q^4;q^4)_k}
	q^{k^2}
	\equiv 0\pmod{\Phi_n(q)}.
	\]
\end{lem}

\pf.
	Put
	\[
	M=\frac{n-1}{2},\qquad L=M-s.
	\]
	We first assume that \(3s\le M\). Applying \eqref{2h-3} with
	\[
	Q=q^2,\qquad a=q^{1+6s},\qquad \delta=q^{1+2s},\qquad b=q^{-4L},
	\]
	and multiplying both sides by \([6s+1]\), we obtain
	\begin{align}
		\sum_{k=0}^{L}
		&[6k+6s+1]
		\frac{(q^{1+6s},q^{1+2s},q^{1-2s};q^2)_k(q^{-4L};q^4)_k}
		{(q^4;q^4)_k(q^{4+4s},q^{4+8s};q^4)_k(q^{2n+1+2s};q^2)_k}
		q^{k^2+2sk+2nk}\notag\\
		&=[6s+1]\,
		\frac{(q^{3+6s},q^{5+6s},q^{2n+2+4s},q^{2n+2};q^4)_\infty}
		{(q^{2n+1+2s},q^{2n+3+2s},q^{4+4s},q^{4+8s};q^4)_\infty}. \label{h-0}
	\end{align}
	
Set
\[
D_s(q)=
q^{-s^2}
\frac{(q^4;q^4)_s(q^4;q^4)_{2s}}
{(q;q^2)_{-s}(q;q^2)_{3s}(q^2;q^4)_s},
\]
and
\[
S_n(q)=\sum_{k=s}^{M}[6k+1]\frac{(q;q^2)_{k-2s}(q;q^2)_{k+2s}(q^2;q^4)_k}
{(q^4;q^4)_{k-s}(q^4;q^4)_{k+s}(q^4;q^4)_k}q^{k^2}.
\]

For \(3s\le M\), we have $\gcd(D_s(q),\Phi_n(q))=1$. Since \(q^n\equiv1\pmod{\Phi_n(q)}\),  thus the left-hand side of \eqref{h-0} is congruent to $D_s(q)S_n(q)$ modulo $\Phi_n(q)$.
	
	On the other hand, the right-hand side of \eqref{h-0} simplifies to
	\[
	[6s+1]\frac{(q^{3+6s},q^{5+6s};q^4)_L}{(q^{4+4s};q^4)_M(q^{4+8s};q^4)_{M-2s}}.
	\]
If $3s=M$, then $[6s+1]=[n]$. If $3s<M$, exactly one of
$3+6s$ and $5+6s$ is congruent to $n$ modulo $4$, and the
corresponding numerator product contains $1-q^n$. Hence the
right-hand side is divisible by $\Phi_n(q)$. Consequently, the desired congruence follows.
	
Finally, if $3s>M$, then for every $s\le k\le M$,
the factor $(q;q^2)_{k+2s}$ contains $1-q^n$. Since all denominator factors are
relatively prime to \(\Phi_n(q)\), every summand is
congruent to zero modulo \(\Phi_n(q)\). Therefore
\[
S_n(q)\equiv0\pmod{\Phi_n(q)}.
\]

This completes the proof.

\begin{lem}     \cite[Lemma 3.3]{02}        \label{lem:cyclotomic-1}
	Let $d>1$ and let $F(q)=P(q)\ Q(q)\in\mathbb Q(q)$,
	where $P(q),Q(q)\in\mathbb Q[q]$ are coprime.
	If $F(q)$ has a finite limit at every primitive $d$th
	root of unity, then $\Phi_d(q)\nmid Q(q).$
	Moreover, if $	F(\zeta)=0$
	for every primitive $d$th root of unity $\zeta$, then $\Phi_d(q)\mid P(q).$
\end{lem}

\noindent \textbf{Proof of Theorem \ref{thm:main-2}}. Put $j=k-2s$. Then the sum in \eqref{2h-1} can be written as
\[
S_n(s)=\sum_{j=0}^{(n-1)/2}T_q(j;s).
\]
Fix a divisor $d>1$ of $n$. Let $\zeta$ be a primitive $d$-th root of unity. Since $n$ is odd, we may write
\[
d=2h+1,\qquad n=(2r+1)d. 
\]

For a nonzero rational function $F(q)$, denote by $\nu_d(F)$ the exponent of $\Phi_d(q)$ in its factorization. For the factors occurring in $T_q(j;s)$, we have
\[
\nu_d((q;q^2)_m)=\left\lfloor\frac{m+h}{d}\right\rfloor, \quad
\nu_d((q^2;q^4)_m)=\left\lfloor\frac{m+h}{d}\right\rfloor, \quad
\nu_d((q^4;q^4)_m)=\left\lfloor\frac{m}{d}\right\rfloor.
\]
Furthermore,
\[
\nu_d([m])=
\begin{cases}
	1,&d\mid m,\\
	0,&d\nmid m.
\end{cases}
\]

Write
\[
3s=ad+y,\qquad 0\le y<d,\qquad j=td+u,\qquad 0\le u<d.
\]
It follows from the preceding valuation formulas that
\begin{equation}
	\nu_d(T_q(td+u;s))=a+U_y(u)+\varepsilon_y(u), \label{2h-13}
\end{equation}
where
\begin{align}
	U_y(u)=\left\lfloor\frac{u+h}{d}\right\rfloor+\left\lfloor\frac{u+2y+h}{d}\right\rfloor
	+\left\lfloor\frac{u+y+h}{d}\right\rfloor-2\left\lfloor\frac{u+y}{d}\right\rfloor,
	\label{2h-14}
\end{align}
and
\[
\varepsilon_y(u)=
\begin{cases}
	1,&d\mid 6u+4y+1,\\
	0,&d\nmid 6u+4y+1.
\end{cases}
\]

First, we show that
\begin{equation}
	U_y(u)\ge0, \qquad U_y(u)=0 \quad\Longleftrightarrow\quad u+2y\le h. \label{2h-15}
\end{equation}

If $u+y<d$, then
$\lfloor(u+y)/d\rfloor=0$, and all three
remaining floor terms in \eqref{2h-14} are
nonnegative. In this case, $U_y(u)=0$ if and only if $	u+2y+h<d$, which is equivalent to $u+2y\le h$. If $u+y\ge d$, then $\lfloor(u+y)/d\rfloor=1$.

If $u+h\ge d$, then
\[
u+2y+h\ge u+y+h\ge d+h>d.
\]
Consequently, all three floor terms in the numerator
of \eqref{2h-14} are at least $1$, and hence
\[
U_y(u)\ge 1+1+1-2=1.
\]

Otherwise, $u+h<d$, so $u\le h$. Since $u+y\ge d$,
we have $y\ge d-u$. It follows that
\[
u+2y+h\ge u+2(d-u)+h=2d-u+h\ge 2d,
\]
where the last inequality follows from $u\le h$. Thus, $\left\lfloor\frac{u+2y+h}{d}\right\rfloor\ge2$.
Moreover, since $u+y\ge d$, we have
\[
u+y+h\ge d+h>d,
\]
and therefore $\left\lfloor\frac{u+y+h}{d}\right\rfloor\ge1$.
Since $u+h<d$, the first floor term in \eqref{2h-14}
is zero. Hence
\[
U_y(u)\ge0+2+1-2=1.
\]

It follows from \eqref{2h-13} and \eqref{2h-15} that every summand $T_q(j;s)$ has nonnegative $\Phi_d(q)$-valuation.

If $a\ge1$, then every summand has positive $\Phi_d(q)$-valuation, and hence
\[
S_n(s)\equiv0\pmod{\Phi_d(q)}.
\]
Similarly, if $y>h/2$, then $u+2y>h$ for every $u\ge0$, so \eqref{2h-15} implies that every summand again has positive valuation.

It remains to consider the case
\[
a=0,\qquad
0\le y\le\left\lfloor\frac h2\right\rfloor.
\]
In this case $3s=y$. Put
\[
	N=h-2y,\qquad D=2N+1=d-4y.
\]
Then $N\ge0$ and $D$ is a positive odd integer. By \eqref{2h-13}--\eqref{2h-15}, only the terms with
\[
0\le u\le N
\]
can have nonzero limits at $q=\zeta$. In particular,
\begin{equation}
	\lim_{q\to\zeta}T_q(td+u;s)=0 \qquad (u>N). \label{2h-17}
\end{equation}

We now use Lemma~\ref{lem:aux-4} to evaluate the remaining terms.
For $0\le u<d$, put
\[
A_t(u)=\lim_{q\to\zeta}T_q(td+u;s).
\]
By the nonnegativity of the \(\Phi_d(q)\)-valuations established
above, all these limits exist and are finite. Moreover, by
\eqref{2h-17},
\[
A_t(u)=0\qquad (u>N).
\]

For \(0\le u\le N\), if \(d\nmid6u+4y+1\),
Lemma~\ref{lem:aux-4} gives
\[
A_{t+1}(u)=\frac{(2t+1)^3}{32(t+1)^3}A_t(u).
\]
If \(d\mid6u+4y+1\), then \(\varepsilon_y(u)=1\). Since \(u\le N\), we have \(U_y(u)=0\), and hence \eqref{2h-13} gives
\[
\nu_d(T_q(td+u;s))\ge1.
\]
Thus \(A_t(u)=0\) for every \(t\ge0\).

Combining these cases and noting that
\[
\prod_{m=0}^{t-1}
\frac{(2m+1)^3}{32(m+1)^3}
=\frac{\binom{2t}{t}^3}{256^t},
\]
we obtain
\[
A_t(u)=\frac{\binom{2t}{t}^3}{256^t}A_0(u)
\qquad (0\le u<d).
\]

Let
\[
B_t=\sum_{u=0}^{d-1}A_t(u).
\]
By \eqref{2h-17}, all terms with $u>N$ vanish. Therefore,
\[
B_t=\sum_{u=0}^{N}A_t(u)=\frac{\binom{2t}{t}^3}{256^t}\sum_{u=0}^{N}A_0(u).
\]
Using  Lemma~\ref{lem:aux-5}, we conclude that
\begin{equation}
	B_t=0 \qquad (t\ge0).  \label{2h-21}
\end{equation}

Finally, since
\[
\frac{n-1}{2}=rd+h,
\]
we can decompose $S_n(s)$ into complete blocks and one final incomplete block:
\[
S_n(s)=
\sum_{t=0}^{r-1}\sum_{u=0}^{d-1}T_q(td+u;s)+\sum_{u=0}^{h}T_q(rd+u;s).
\]

Taking the limit as $q\to\zeta$, every complete block in the first sum tends to $B_t=0$ by \eqref{2h-21}. For the last incomplete block, all terms with $u>N$ vanish by \eqref{2h-17}, and the remaining terms sum to $B_r=0$. Hence
\[
\lim_{q\to\zeta}S_n(s)=0.
\]

Writing
\[
S_n(s)=\frac{P(q)}{Q(q)},\qquad P(q),Q(q)\in\mathbb Q[q],\qquad \gcd(P(q),Q(q))=1,
\]
Lemma~\ref{lem:cyclotomic-1} yields
\[
\Phi_d(q)\mid P(q)\quad\text{and}\quad\Phi_d(q)\nmid Q(q).
\]
Since this holds for every divisor $d>1$ of $n$,
and the cyclotomic polynomials are pairwise
relatively prime, we obtain
\[
[n]=\prod_{\substack{d\mid n\\d>1}}\Phi_d(q)\mid P(q),\qquad \gcd([n],Q(q))=1.
\]
Hence
\[
S_n(s)\equiv0\pmod{[n]}.
\]

This completes the proof.\\

\noindent \textbf{Proof of Theorem \ref{thm:main-1}}. Put
\[
F_q(k;s)=\frac{(q;q^2)_{k-2s}(q;q^2)_{k+2s}(q^2;q^4)_k}
{(q^4;q^4)_{k-s}(q^4;q^4)_{k+s}(q^4;q^4)_k}
q^{k^2}, \qquad W_q(k;s)=[6k+1]F_q(k;s)
\]
	and
	\[
	S_n(q)=\sum_{k=s}^{(n-1)/2}W_q(k;s).
	\]
	We shall prove that $S_n(q)\equiv0\pmod{[n]}$.
	
	Let $d>1$ be an arbitrary divisor of $n$. Write
	$d=2h+1$, and let $\zeta$ be a primitive $d$th root of unity.
	For a nonzero rational function $f(q)$, denote by
	$\nu_d(f)$ the multiplicity of $\Phi_d(q)$ in $f(q)$.
	
	We derive that
\begin{equation}
	\begin{cases}
	\nu_d((q;q^2)_m)
	=\left\lfloor\frac{m+h}{d}\right\rfloor,\\
	\nu_d((q^2;q^4)_m)
	=\left\lfloor\frac{m+h}{d}\right\rfloor,\\
	\nu_d((q^4;q^4)_m)
	=\left\lfloor\frac{m}{d}\right\rfloor \quad (m\ge 0).
	\end{cases}          \label{3h-1}
\end{equation} 
The first two formulas also hold for negative integers $m$. The indices in the denominator are nonnegative throughout the summation range, so the third formula applies to all denominator factors appearing below. Write
	\[
	k=\ell d+u,\qquad 0\le u\le 2h.
	\]
We also write $s$ in one of the following two forms:
\begin{equation}
	s=td+r
	\qquad\text{or}\qquad
	s=td-r,
	\qquad 0\le r\le h.
	 \label{3h-2}
\end{equation} 
When the remainder is zero, we use the first representation.
	
We deduce that
	\[
	\nu_d([6k+1])=\varepsilon_d(u)=
	\begin{cases}
		1,&d\mid 6u+1,\\
		0,&d\nmid 6u+1.
	\end{cases}
	\]
Applying \eqref{3h-1} to $W_q(k;s)$ and simplifying, we obtain, in either case of \eqref{3h-2},
\begin{equation}
	\nu_d(W_q(k;s))=\varepsilon_d(u)+V_r(u), \label{3h-3}
\end{equation} 
where
\[
	V_r(u)=
\left\lfloor\frac{u-2r+h}{d}\right\rfloor
+\left\lfloor\frac{u+2r+h}{d}\right\rfloor
+\left\lfloor\frac{u+h}{d}\right\rfloor
-\left\lfloor\frac{u-r}{d}\right\rfloor
-\left\lfloor\frac{u+r}{d}\right\rfloor.
\]
Expressing the floor functions in terms of indicator functions gives
	\begin{align}
		V_r(u)={}&
		-\mathbf 1_{\{u<2r-h\}}
		+\mathbf 1_{\{u\ge h+1+2r\}}+\mathbf 1_{\{u\ge h+1-2r\}} \notag\\
		&+\mathbf 1_{\{u\ge 3h+2-2r\}}
		+\mathbf 1_{\{u\ge h+1\}}
		+\mathbf 1_{\{u<r\}}
		-\mathbf 1_{\{u\ge 2h+1-r\}}.    \label{3h-5}
	\end{align}
It follows that, when $0\le r<h/3$, we have
\begin{equation}
	V_r(u)=
	\begin{cases}
		1,&0\le u<r,\\
		0,&r\le u\le h-2r,\\
		1,&h+1-2r\le u\le h,\\
		2,&h+1\le u\le h+2r,\\
		3,&h+1+2r\le u\le 2h-r,\\
		2,&2h+1-r\le u\le 2h,
	\end{cases}
 \label{3h-6}
\end{equation} 
where empty intervals are omitted. In particular,
\begin{equation}
	V_r(u)=0
	\quad\Longleftrightarrow\quad
	r\le u\le h-2r.
	\label{3h-7}
\end{equation}
	If $r=h/3$, then
\begin{equation}
	V_r(u)=
	\mathbf 1_{\{u\ge r+1\}}
	+\mathbf 1_{\{u\ge 3r+1\}}
	+\mathbf 1_{\{u<r\}},
	\label{3h-8}
\end{equation} 
	so that $V_r(u)=0$ only when $u=r$.
	In this case $d=6r+1$, and hence $\varepsilon_d(r)=1$.
	Finally, if $r>h/3$, then
\begin{equation}
	V_r(u)\ge1
	\qquad(0\le u\le2h).
	\label{3h-9}
\end{equation} 
	Indeed, this follows directly from \eqref{3h-5}: if $u<r$, the term
	$\mathbf 1_{\{u<r\}}$ is $1$, and any occurrence of the
	negative term $-\mathbf 1_{\{u<2r-h\}}$ is compensated by
	$\mathbf 1_{\{u\ge h+1-2r\}}$. If $u\ge r$, then
	$\mathbf 1_{\{u\ge h+1-2r\}}=1$, while any occurrence of
	$-\mathbf 1_{\{u\ge2h+1-r\}}$ is compensated by
	$\mathbf 1_{\{u\ge h+1\}}$.
	
	We now distinguish two cases.
	
	\medskip
	\noindent\textbf{Case 1.} $r\ge h/3$.
	
	If $r>h/3$, \eqref{3h-3} and \eqref{3h-9} imply that
	\[
	\nu_d(W_q(k;s))\ge1
	\]
	for every $k$ in the summation range.
	If $r=h/3$, the same conclusion follows from \eqref{3h-8} and
	$\varepsilon_d(r)=1$.
	Thus every summand vanishes at $q=\zeta$, and consequently $	S_n(\zeta)=0.$
	
	\medskip
	\noindent\textbf{Case 2.} $0\le r<h/3$.
	
	By \eqref{3h-3} and \eqref{3h-7}, the only residues $u$ for which
	$W_q(\ell d+u;s)$ may not vanish at $q=\zeta$ are
\begin{equation}
	r\le u\le h-2r. \label{3h-11}
\end{equation} 
	Moreover, for every $u$ in this interval, we have
	\[
		\nu_d(F_q(\ell d+u;s))=V_r(u)=0. 
	\]
	Hence the corresponding values of $F_q$ are finite and
	nonzero at $q=\zeta$.
	
By Lemma~\ref{lem:aux-2}, setting $q=\zeta$, we obtain
\[
	\sum_{k=r}^{h}W_\zeta(k;r)=0. 
\]
	The condition $r\le(d-1)/4$ follows from $r<h/3$.
	By \eqref{3h-6}, the terms with $h-2r<k\le h$ vanish at $q=\zeta$.
	Therefore, we have
\begin{equation}
	\sum_{u=r}^{h-2r}W_\zeta(u;r)=0.  \label{3h-14}
\end{equation}

A direct calculation gives
\begin{equation}
		\frac{F_q(k+1;s)}{F_q(k;s)}
		=q^{2k+1}
		\frac{(1-q^{2k-4s+1})(1-q^{2k+4s+1})
			(1-q^{4k+2})}
		{(1-q^{4k-4s+4})(1-q^{4k+4s+4})
			(1-q^{4k+4})}.
  \label{3h-15}
\end{equation}
	Let $K=\ell d+u$. Substituting $q=\zeta$ into \eqref{3h-15}, and using either representation in \eqref{3h-2}, we obtain
\begin{equation}
	\frac{F_\zeta(\ell d+u+1;s)}
	{F_\zeta(\ell d+u;s)}
	=
	\frac{F_\zeta(u+1;r)}
	{F_\zeta(u;r)}      \label{3h-16}
\end{equation}
	for $r\le u<h-2r$.
	In the case $s=td-r$, the first two factors in the
	numerator and the first two factors in the denominator
	are interchanged, which does not change their products.
	
	The denominators in \eqref{3h-16} are nonzero, since their corresponding exponents are $	4(u-r+1)$, $4(u+r+1)$, $4(u+1)$,
	and the integers inside the parentheses lie between
	$1$ and $h$. Thus none of these exponents is divisible
	by $d$. It follows by induction on $u$ that there exists a constant
	$C_\ell$ such that
	\[
		F_\zeta(\ell d+u;s)=C_\ell F_\zeta(u;r),
	\qquad r\le u\le h-2r.
	\]
	We may take
	\[
	C_\ell=\frac{F_\zeta(\ell d+r;s)}{F_\zeta(r;r)}.
	\]
	Since $[6(\ell d+u)+1]_\zeta=[6u+1]_\zeta$, we obtain
\begin{equation}
	W_\zeta(\ell d+u;s)=C_\ell W_\zeta(u;r),
	\qquad r\le u\le h-2r.   \label{3h-18}
\end{equation}

	Combining \eqref{3h-14} and \eqref{3h-18}, we conclude that
\begin{equation}
	\sum_{u=r}^{h-2r}W_\zeta(\ell d+u;s)=0.   \label{3h-19}
\end{equation}
	All terms in a complete block outside this interval
	vanish at $q=\zeta$.
	
	It remains to consider the initial and terminal blocks.
	Write
	\[
	n=md,\qquad m=2M+1.
	\]
	Then
	\[
	\frac{n-1}{2}=Md+h.
	\]
	
	Suppose first that $s=td+r$.
	If $M\ge1$, the inequality
	$s\le ((2M+1)d-1)/4$ implies $t\le M-1$.
	Indeed, if $t\ge M$, then $s\ge Md$, contradicting $4Md>(2M+1)d-1$.
	The summation range can be divided into the initial block $	td+r\le k\le(t+1)d-1$,
	the intermediate complete blocks
	\[
	\ell d\le k\le(\ell+1)d-1,
	\qquad t+1\le\ell\le M-1,
	\]
	and the terminal block $Md\le k\le Md+h$. 
	Each block contains the entire interval
	$\ell d+[r,h-2r]$, and hence has sum zero by \eqref{3h-19}.
	
	If $M=0$, then $n=d$ and $s\le h/2<d$, so $t=0$. The summation range is $r\le k\le h$, and \eqref{3h-19}, together with the vanishing of the terms outside \eqref{3h-11}, again gives $S_n(\zeta)=0$.
	
	Now suppose that $s=td-r$, where $r>0$. Then $t\ge1$, and the bound on $s$ implies $t\le M$. Otherwise,
	\[
	s\ge(M+1)d-h=Md+h+1,
	\]
	contrary to $s\le((2M+1)d-1)/4$. Writing
	\[
	s=(t-1)d+(d-r),
	\]
	we see that the initial block $(t-1)d+d-r\le k\le td-1$
	has residues $d-r\le u\le d-1$. Since $d-r\ge h+1$, all its terms vanish at $q=\zeta$.
	The remaining range consists of the complete blocks
	\[
	\ell d\le k\le(\ell+1)d-1,
	\qquad t\le\ell\le M-1,
	\]
	and the terminal block $	Md\le k\le Md+h.$
	Each of these blocks contains the entire interval $\ell d+[r,h-2r]$, so its sum is zero by \eqref{3h-19}. This also covers the case $t=M$, when there are no intermediate complete blocks.
	
	We have proved that $S_n(\zeta)=0$ for every primitive $d$th root of unity $\zeta$. Since $d>1$ was an arbitrary divisor of $n$, this holds
	for every such divisor.
	
	Finally, the valuation estimates above show that $S_n(q)$
	has a finite value at every primitive $d$th root of unity
	with $d\mid n$ and $d>1$.
	Write
	\[
	S_n(q)=\frac{A(q)}{B(q)},
	\qquad A(q),B(q)\in\mathbb Q[q],
	\qquad \gcd(A(q),B(q))=1.
	\]
	By Lemma~\ref{lem:cyclotomic-1}, we have $\Phi_d(q)\mid A(q)$
	for every $d\mid n,\ d>1$. Since the cyclotomic polynomials are pairwise coprime,
	it follows that
	\[
	\prod_{\substack{d\mid n\\d>1}}\Phi_d(q)
	\mid A(q).
	\]
	Recalling that
	\[
	[n]=\frac{1-q^n}{1-q}
	=\prod_{\substack{d\mid n\\d>1}}\Phi_d(q),
	\]
	we conclude that
\[
	S_n(q)\equiv0\pmod{[n]}.
\]
	This completes the proof.

\section{Proofs of Main Results} 	

\noindent\textbf{Proof of Theorem \ref{Q-1}}.  Multiplying both sides of  \eqref{Guo-Xiao-1} by the factor $(q^2;q^4)_{3s}$, we obtain
\[
\begin{aligned}
	\sum_{k=2s}^{(n-1)/2+2s}&[6k+1]
	\frac{(q;q^2)_{k-2s}(q;q^2)_{k+4s}(q^2;q^4)_{k+s}}
	{(q^4;q^4)_{k-2s}(q^4;q^4)_{k+s}^2}q^{(k-2s)^2}\\
	&\equiv
	(-q)^{(1-n)/2}[n](q^2;q^4)_{3s}
	\left\{1+\frac{(n^2-1)(1-q)^2}{24}[n]^2\right\}
	\pmod{\Phi_n(q)^4}.
\end{aligned}
\]
Note that $\gcd([n],\Phi_n(q)^4)=\Phi_n(q)$, and hence the least common multiple of $[n]$ and $\Phi_n(q)^4$ is $[n]\Phi_n(q)^3$. Moreover, the right-hand side of the above congruence is divisible by $[n]$. Therefore, combining the above $q$-congruence with Theorem \ref{thm:main-2}, we obtain
\begin{align}
	\sum_{k=2s}^{(n-1)/2+2s}&[6k+1]
	\frac{(q;q^2)_{k-2s}(q;q^2)_{k+4s}(q^2;q^4)_{k+s}}
	{(q^4;q^4)_{k-2s}(q^4;q^4)_{k+s}^2}q^{(k-2s)^2}\notag\\
	&\equiv
	(-q)^{(1-n)/2}[n](q^2;q^4)_{3s}
	\left\{1+\frac{(n^2-1)(1-q)^2}{24}[n]^2\right\}
	\pmod{[n]\Phi_n(q)^3}. \label{5h-1}
\end{align}

By the definition of $p_{\min}(n)$ as the smallest prime divisor of $n$, we have
\[
6s<p_{\min}(n)\quad \Longleftrightarrow \quad
\gcd\big((q^2;q^4)_{3s},[n]\Phi_n(q)^3\big)=1.
\]
Thus, dividing both sides by $(q^2;q^4)_{3s}$ in \eqref{5h-1}, we arrive at Theorem \ref{Q-1}.  \\

\noindent\textbf{Proof of Theorem \ref{Q-2}}. Combining \eqref{Guo-Xiao-2} and Theorem \ref{thm:main-1},  the desired congruence follows from the fact that the least common multiple of $[n]$ and $\Phi_n(q)^3$ is $[n]\Phi_n(q)^2$.

\section*{Declarations}

	\begin{flushleft}
		\textbf{Conflicts of Interest:}	The author declares that he has no conflict of interest.\\[13pt]
		
		\textbf{Data Availability Statement:} Not applicable.
	\end{flushleft}

\end{document}